\documentclass[reqno,10pt]{amsart}

\usepackage{amsfonts,amsmath,amssymb,amsthm,enumerate,comment}
\usepackage{hyperref}

\newtheorem{theorem}{Theorem}[section]
\newtheorem{lemma}{Lemma}[section]

\theoremstyle{remark}
\newtheorem{remark}{Remark}[section]
\numberwithin{equation}{section}
\newcommand{\ip}[2]{\langle #1,#2\rangle}
\newcommand{\CP}{\mathbb{CP}}
\newcommand{\R}{\mathbb R}

\theoremstyle{definition}

\DeclareMathOperator{\tr}{tr}

\begin{document}
	
\title[4D ancient solutions to the Ricci flow with WPIC]
{Four-dimensional ancient solutions to the Ricci flow with nonnegative isotropic curvature}

\author[Huai-Dong Cao and Junming Xie]{Huai-Dong Cao$^{\dag }$ and Junming Xie}

\address{Department of Mathematics, Lehigh University, Bethlehem, PA 18015}
\email{huc2@lehigh.edu}

\thanks{$^{\dag }$Research partially supported  by a grant from the Simons Foundation.}

\address{Department of Mathematics, UCSB, Santa Barbara, CA 93106}
\email{junming-xie@ucsb.edu}

\begin{abstract} 
	We prove that, in dimension four, every complete ancient  solution to the Ricci flow with nonnegative isotropic curvature has nonnegative curvature operator. 
\end{abstract}

\maketitle

\section{Introduction}\label{sec:intro}

This is a follow-up to our earlier paper  \cite{Cao-Xie:25}, in which we studied complete ancient solutions $(M^4,g(t))$ of the Ricci flow
\[
\frac{\partial g}{\partial t}=-2Rc,\qquad -\infty<t\le0.
\]
In particular, we proved that if the isotropic curvature is nonnegative (WPIC), then the Ricci tensor is $2$-nonnegative and $|Rm|\le R$. We also asked \cite[Question~6.1]{Cao-Xie:25} whether WPIC forces
the curvature operator itself to be nonnegative.

On any four-manifold,  after fixing a local orientation and with respect to the Hodge decomposition of two-forms, the curvature operator has the block form (see, e.g., 
\cite[Section~2.2]{Cao-Xie:23})
\begin{equation}\label{eq:blocks}
	Rm=\begin{pmatrix}
		A&B\\
		{}^t\!B&C
	\end{pmatrix}
	\quad\text{on }\wedge^+\oplus\wedge^-,
	\qquad \tr A=\tr C=\frac R4,
\end{equation}
where $\wedge^+$ and $\wedge^-$ are the spaces of self-dual and
anti-self-dual two-forms, respectively. Denote the eigenvalues of
$A$ and $C$ by $A_1\le A_2\le A_3$ and $C_1\le C_2\le C_3$,
respectively. Then WPIC  \cite{Hamilton:97, MM:88} is equivalent to the inequalities
\[
A_1+A_2\ge0\qquad\text{and}\qquad C_1+C_2\ge0,
\]
and positive isotropic curvature (PIC) means both
inequalities being strict.

The following theorem gives an affirmative answer to our question.
\begin{theorem}\label{thm:ancient}
	Let $(M^4,g(t))$, $-\infty<t\le0$, be a four-dimensional complete ancient solution to the Ricci flow with nonnegative isotropic curvature. Then $(M^4,g(t))$ has nonnegative curvature operator $Rm\geq 0$.
\end{theorem}

\begin{remark} Based on the works of \cite{Brendle:14, Hamilton:97}, 
	Cho--Li \cite[Lemma~4.4]{Cho-Li:23}
	proved the conclusion of
	Theorem~\ref{thm:ancient} under the assumption of uniformly positive
	isotropic curvature. As observed in \cite[Remark~6.2]{Cao-Xie:25},
	uniform PIC is strictly stronger than PIC.
\end{remark}

As applications, we obtain the following consequences:

\smallskip
\noindent\emph{Harnack estimate.}
Suppose that the flow in Theorem~\ref{thm:ancient} has uniformly bounded
curvature on each compact time interval. Then, Hamilton's matrix Harnack
estimate \cite{Hamilton:93} is valid for the ancient flow. In particular, the trace Harnack inequality holds; namely, 
 for every $(x,t)$ and every $V\in T_xM$,
\begin{equation}\label{trace}
  \partial_t R+2\ip{\nabla R}{V}+2Rc(V,V)\ge0.
\end{equation}
Taking $V=0$, we see that $R(x,t)$ is nondecreasing in $t$ for each fixed $x$.

\smallskip
\noindent\emph{Type~I ancient solutions.}
Let $(M^4,g(t))$ be as in Theorem~\ref{thm:ancient}. Suppose that
$M$ is connected and that the flow is nonflat,
$\kappa$-noncollapsed, and of Type~I in the sense of
\cite[Definition~2.1]{Li:24}. By Theorem~\ref{thm:ancient}, the flow
has  $Rm\geq 0$ and hence is weakly $\mathrm{PIC}_2$.
It follows from Li \cite[Theorem~1.2]{Li:24} and Lynch--Royo Abrego
\cite[Corollary~1.4]{LR:24} that the flow is a finite isometric
quotient of a standard flow on $ S^4, \CP^2, S^2\times S^2, 
 S^3\times\R, S^2\times\R^2.$  [On $S^2\times S^2$, the two round factors shrink independently and may have different extinction times.]

\smallskip
\noindent\emph{Gradient Ricci solitons.}
By Theorem~\ref{thm:ancient},  
we see that every complete 4D gradient shrinking or
steady Ricci soliton with WPIC has  $Rm\geq 0$.
In the steady case, Deng's classification \cite[Theorem~1.5]{Deng:26}
therefore yields the following refinement of \cite[Corollary~1.2]{Cao-Xie:25}: \ Let $(M^4,g,f)$ be a complete, nonflat,
$\kappa$-noncollapsed gradient steady soliton with WPIC.
Up to scaling, $(M^4,g)$ is isometric to one of the following.
\begin{enumerate}[(a)]
  \item The product of the three-dimensional Bryant soliton with a line.
  \item The four-dimensional Bryant soliton.
  \item A member of Lai's family of nonrotationally symmetric
  $\mathbb Z_2\times O(3)$-invariant steady solitons
  \cite[Theorem~1.1]{Lai:24}, as defined in \cite[Section~1]{Deng:26}.
\end{enumerate}

\smallskip
The main difficulty in proving Theorem~\ref{thm:ancient} is to
control the off-diagonal block $B$, which does not enter the
inequalities defining WPIC. Under uniform PIC, Cho--Li
\cite[proof of Lemma~4.4]{Cho-Li:23} showed that the largest
singular value $B_3$ of $B$ satisfies $B_3^2\le A_1C_1$.
This estimate can fail even when $Rm\ge0$. On the product of a
shrinking round two-sphere of curvature $k$ and a flat plane,
for instance, $A_1=C_1=0$ and $B_3=k/2$.

For a complete ancient flow with WPIC, $A,C\ge0$ by
\cite[Proposition~5.1(a)]{Cao-Xie:25}. At each point we fix $A$ and $C$
and project $B$ onto the convex set of off-diagonal
blocks for which the curvature operator is nonnegative.
Writing $\widehat B$ for the projection, we must show that
$d=|B-\widehat B|$ vanishes identically. The key is to use the
midpoint $(B+\widehat B)/2$ to estimate the reaction term for
a smooth lower support of $d$.

\subsection*{Organization of the paper}
Section~\ref{sec:prelim} recalls Hamilton's evolution equations
in our normalization. In Section~\ref{sec:midpoint}, we construct
a supporting functional for $d$ in Lemma~\ref{lem:support} and use
the cofactor estimate of Lemma~\ref{lem:cofactor} to prove the
reaction estimate in Lemma~\ref{lem:reaction}. In
Section~\ref{sec:pinching}, we compare this estimate with the
evolution equation for $R$ to obtain \eqref{eq:d-evolution}.
The maximum principle then gives $d\equiv0$, proving
Theorem~\ref{thm:ancient}.

\subsection*{AI Declaration}
The authors acknowledge the use of ChatGPT (OpenAI) as an interactive aid in developing the mathematical arguments and refining the exposition of this paper. The authors have independently verified all mathematical statements and proofs and take full responsibility for the final content of the paper.

\medskip
\section{Preliminaries}\label{sec:prelim}

In this section, we fix our notation and collect several basic facts that we shall use later.  
As in \cite{Cao-Xie:23,Cao-Xie:25}, we write $Rm$, $Rc=\{R_{ij}\}$
and $R$ for the curvature operator, the Ricci tensor and the scalar
curvature, respectively. For matrices we use the inner product
$\langle X,Y\rangle=\tr({}^t\!X Y)$ and its associated norm $|\cdot|$.

An algebraic curvature operator $S$ on $\wedge^2\mathbb R^4$
is a symmetric endomorphism satisfying the first Bianchi identity.
In the decomposition \eqref{eq:blocks}, this identity is equivalent
to $\tr A=\tr C$. Thus, with $R=2\tr S$, we have $\tr A=\tr C=R/4$.

We choose orthonormal bases of $\wedge^\pm$ in which Hamilton's
formula \cite[pp.~157--158]{Hamilton:86} for $S^\sharp$ takes the form
\begin{equation}\label{eq:evolution}
	S^\sharp=2\begin{pmatrix}
		A^\sharp&B^\sharp\\
		{}^t\!(B^\sharp)&C^\sharp
	\end{pmatrix},
\end{equation}
where $D^\sharp$ denotes the cofactor matrix of $D$. This formula is preserved under independent changes of basis in $SO(3)$ on $\wedge^+$ and $\wedge^-$.

Following Hamilton \cite[p.~155]{Hamilton:86}, we work in a moving
orthonormal frame $\{e_i\}_{i=1}^4$ satisfying
\[
\frac{\partial}{\partial t}e_i=\sum_{j=1}^4 R_{ij}e_j.
\]
Set 
$$\mathcal L:=\partial_t-\Delta,\qquad Q(S):=2(S^2+S^\sharp).$$
With the normalization in \cite[Lemma~2.4 and Remark~2.1]{Cao-Xie:25},
the curvature operator satisfies
\begin{equation}\label{eq:sol}
	\mathcal L Rm=Q(Rm).
\end{equation}
By \eqref{eq:blocks} and \eqref{eq:evolution}, the diagonal
blocks of \eqref{eq:sol} satisfy
\begin{equation}\label{eq:block-evolution}
	\mathcal L A=2(A^2+2A^\sharp+B\,{}^t\!B),\qquad
	\mathcal L C=2(C^2+2C^\sharp+{}^t\!B B).
\end{equation}

Since $\tr(A^2+2A^\sharp)=(\tr A)^2$ and $\tr A=R/4$,
taking the trace of the first equation in \eqref{eq:block-evolution}
gives
\begin{equation}\label{eq:R-evolution}
	\mathcal L R=\frac{R^2}{2}+8|B|^2.
\end{equation}

\medskip
\section{A midpoint estimate for the reaction term}
\label{sec:midpoint}

In this section, we establish an algebraic estimate for the
reaction term to be used in the proof of the main theorem.

Let $S$ be an algebraic curvature operator with blocks as in
\eqref{eq:blocks} and $A,C\ge0$. Set
\begin{equation*}
	S_Z:=\begin{pmatrix}A&Z\\{}^t\!Z&C\end{pmatrix},\qquad
	\mathcal K(A,C):=\{Z:S_Z\ge0\},
\end{equation*}
and
\begin{equation*}
	d(S):=\operatorname{dist}(B,\mathcal K(A,C))
	=\inf_{Z\in\mathcal K(A,C)}|B-Z|.
\end{equation*}
By Ando's factorization theorem \cite[Theorem~I.1]{Ando:78}
(see also \cite[Theorem~5.11]{MKX:19}),
\begin{equation}\label{eq:contractions}
	\mathcal K(A,C)=\{A^{1/2}KC^{1/2}:{}^{t}\!K K\le I\}.
\end{equation}
Indeed, testing $S_Z$ on $(tu,v)$ for all $t\in\mathbb R$ shows
that $S_Z\ge0$ is equivalent to
\[
|\langle u,Zv\rangle|^2\le\langle Au,u\rangle\langle Cv,v\rangle
\qquad\text{for all } u,v\in\mathbb R^3.
\]
It follows that $Z$ vanishes on $\ker C$ and maps into
$\operatorname{im}A$. On the respective ranges of $A$ and $C$,
the above inequality implies that $A^{-1/2}ZC^{-1/2}$ is a contraction. Extending this
map by zero gives \eqref{eq:contractions}. The converse follows
from the Cauchy--Schwarz inequality.

It follows from \eqref{eq:contractions} that $\mathcal K(A,C)$ is
compact and convex. Moreover, $d(S)$ is continuous, since it is
the minimum of $|B-A^{1/2}KC^{1/2}|$ over the fixed compact
set of contractions $K$. It is homogeneous
of degree one, independent of the frame and orientation, and zero
precisely when $S\ge0$.

Let $\widehat B$ be the projection of $B$ onto $\mathcal K(A,C)$
and set $\widehat S=S_{\widehat B}$. We need a lower support for
$d$ that remains valid as all three blocks vary.

\begin{lemma}\label{lem:support}
	Suppose that $d=d(S)>0$, $\ker A\subset\ker{}^t\!B$ and
	$\ker C\subset\ker B$. Set $X:=(B-\widehat B)/d$. Then
	$\langle X,\widehat B\rangle\ge0$ and there exist symmetric
	$3\times3$ matrices $U$ and $V$ such that
	\[
	N:=\begin{pmatrix}
		U&-X\\
		-{}^t\!X&V
	\end{pmatrix}\ge0,\qquad N\widehat S=0.
	\]
	Moreover, the linear functional
	$\ell:=-\tfrac12\langle N,\cdot\rangle$
	supports $d$ from below at $S$.
\end{lemma}

\begin{proof}
	First, since $\widehat B$ is the projection of $B$ onto the
	closed convex set $\mathcal K(A,C)$, $X$ is a unit outward
	normal to $\mathcal K(A,C)$ at $\widehat B$. Hence
	\begin{equation}\label{eq:max-B-hat}
		\langle X,Z-\widehat B\rangle\le0
	\end{equation}
	for any $Z\in\mathcal K(A,C)$. Thus $\widehat B$ maximizes
	$\langle X,Z\rangle$ over $\mathcal K(A,C)$. In particular,
	taking $Z=0$ gives $\langle X,\widehat B\rangle\ge0$.
	
	We next show the existence of $N$. By the kernel assumptions,
	$B$ maps $\operatorname{im}C$ into $\operatorname{im}A$
	and vanishes on $\ker C$. By \eqref{eq:contractions}, the
	same holds for every $Z\in\mathcal K(A,C)$ and hence for $X$.
	Thus, we may first work on
	$\operatorname{im}A\oplus\operatorname{im}C$, where the
	restrictions of $A$ and $C$ to their respective ranges
	are positive definite.
	
	Consider a singular value decomposition
	\[
	A^{1/2}XC^{1/2}
	=\sum_{i=1}^r\sigma_i u_i\,{}^t\!v_i,
	\]
	where $\sigma_1,\ldots,\sigma_r$ are the nonzero singular
	values of $A^{1/2}XC^{1/2}$ and $\{u_i\}_{i=1}^r$ and
	$\{v_i\}_{i=1}^r$ are orthonormal sets. Set
	\[
	p_i:=A^{-1/2}u_i,\qquad q_i:=C^{-1/2}v_i,
	\qquad
	N:=\sum_{i=1}^r\sigma_i
	\begin{pmatrix}p_i\\-q_i\end{pmatrix}
	\begin{pmatrix}{}^t\!p_i&-{}^t\!q_i\end{pmatrix}.
	\]
	Clearly, $N\ge0$ and its upper right block is $-X$.
	Moreover, since $\langle Ap_i,p_i\rangle
	=\langle Cq_i,q_i\rangle=1$, we have
	\begin{equation}\label{eq:NS_Z}
		\langle N,S_Z\rangle
		=2\sum_{i=1}^r\sigma_i-2\langle X,Z\rangle.
	\end{equation}
	On the other hand, if we set
	$K_0:=\sum_{i=1}^r u_i\,{}^t\!v_i$, it is easy to check that
	${}^t\!K_0K_0\le I$.
	Thus, by \eqref{eq:contractions} and \eqref{eq:max-B-hat}, we obtain
	\[
	\langle X,\widehat B\rangle
	\ge\langle X,A^{1/2}K_0C^{1/2}\rangle
	=\sum_{i=1}^r\sigma_i.
	\]
	Since $N,\widehat S\ge0$, taking $Z=\widehat B$ in
	\eqref{eq:NS_Z} and using the preceding inequality, we obtain
	\[
	0\le |N^{1/2}\widehat S^{1/2}|^2
	=\langle N,\widehat S\rangle
	=2\sum_{i=1}^r\sigma_i-2\langle X,\widehat B\rangle
	\le0.
	\]
	Therefore, $N\widehat S=0$. Extending $N$ by zero on $\ker A\oplus\ker C$, we obtain the desired matrix $N$.
	
	Finally, we show that $\ell$ supports $d$ from below at $S$. Let $S'$ be any algebraic curvature operator with blocks
	$A',B',C'$ satisfying $A',C'\ge0$. For any
	$Z\in\mathcal K(A',C')$, we have
	\[
	\begin{aligned}
		\ell(S')
		&=-\frac12\left\langle N,
		\begin{pmatrix}
			A'&Z\\
			{}^t\!Z&C'
		\end{pmatrix}\right\rangle
		+\langle X,B'-Z\rangle\\
		&\le\langle X,B'-Z\rangle
		\le |B'-Z|,
	\end{aligned}
	\]
	where we have used $N\ge0$, the definition of
	$\mathcal K(A',C')$ and $|X|=1$.
	Taking the infimum over $Z\in\mathcal K(A',C')$ gives
	$\ell(S')\le d(S')$. Moreover, since $N\widehat S=0$
	and $B-\widehat B=dX$, we have
	\[
	\ell(S)=\langle X,B-\widehat B\rangle=d(S).
	\]
	This completes the proof.
\end{proof}

Let $X$ be as in Lemma~\ref{lem:support}. By the singular value
decomposition, after independent changes of basis in $SO(3)$
on $\wedge^+$ and $\wedge^-$, we may assume that
\begin{equation}\label{eq:X}
	X=\pm\operatorname{diag}(x_1,x_2,x_3),
	\qquad x_i\ge0,\qquad \sum_{i=1}^3x_i^2=1.
\end{equation}
Since $\widehat S\ge0$, evaluating its quadratic form on
$(u,-u)$ for all $u\in\mathbb R^3$ yields $A+C-\widehat B-{}^t\!\widehat B\ge0$.
Taking the trace and using $\tr A=\tr C=R/4$, we obtain
\begin{equation}\label{eq:trace-bound}
	\tr\widehat B\le R/4.
\end{equation}

\begin{lemma}\label{lem:cofactor}
	Let $X$ be as in Lemma~\ref{lem:support} and set $Z=2X^\sharp$. If $R=4$, then
	\[
	|Z|^2-1\le\min\left\{|Z-\widehat B|^2,\frac13\right\}.
	\]
\end{lemma}

\begin{proof}
	It suffices to consider the case where $|Z|>1$. In the bases chosen in \eqref{eq:X}, we have $Z\ge0$.
	Thus, since $\sum_i x_i^2=1$, we obtain
	\[
	1<|Z|\le\tr Z=2\sum_{i<j}x_ix_j\le2.
	\]
	Moreover, by Schur's inequality with exponent $2$
	(see \cite[Corollary~4]{KDLM:05}), we obtain
	\[
	(\tr Z-1)^2-3(|Z|^2-1)
	=4\sum_{\rm cyc}x_1^2(x_1-x_2)(x_1-x_3)\ge0.
	\]
	On the other hand, by \eqref{eq:trace-bound} and the
	Cauchy--Schwarz inequality,
	\[
	0<\tr Z-1\le\tr(Z-\widehat B)\le\sqrt3\,|Z-\widehat B|.
	\]
	Combining the above inequalities yields
	\[
	|Z|^2-1\le\frac13(\tr Z-1)^2
	\le\min\left\{|Z-\widehat B|^2,\frac13\right\},
	\]
	which proves the lemma.
\end{proof}

\begin{lemma}\label{lem:reaction}
	Under the assumptions of Lemma~\ref{lem:support}, we have
	$R>0$ and
	\begin{equation}\label{eq:reaction}
		\ell(Q(S))\le\frac dR
		\left(\frac{R^2}{2}+8|\overline B|^2\right),
	\end{equation}
	where $\overline B:=(B+\widehat B)/2$.
\end{lemma}

\begin{proof}
	First, since $A,C\ge0$ and $\tr A=\tr C=R/4$, we have
	$R\ge0$, with equality only if $A=C=0$. The kernel inclusions then imply $B=0$, contradicting $d>0$.
	
	By \eqref{eq:X} and the nonnegativity of $N$, we have
	$U_{ii}+V_{ii}\ge2\sqrt{U_{ii}V_{ii}}\ge2x_i$ for each $i$.
	Since $N\widehat S=0$ and $B-\widehat B=dX$, we obtain
	\begin{equation}\label{eq:N-S^2}
		\begin{aligned}
			\langle N,S^2\rangle
			&=\langle N,(S-\widehat S)^2\rangle\\
			&=d^2\sum_i x_i^2(U_{ii}+V_{ii})\\
			&\ge2d^2\sum_i x_i^3
			\ge\frac{2d^2}{\sqrt3},
		\end{aligned}
	\end{equation}
	where the last inequality follows from H\"older's
	inequality and $\sum_i x_i^2=1$.
	
	On the other hand, since $\widehat S\ge0$, we have
	$\widehat S^\sharp\ge0$ by Hamilton
	\cite[p.~176]{Hamilton:86}. Thus, $\langle N,\widehat S^\sharp\rangle
	\ge0$. As $S^\sharp$ and
	$\widehat S^\sharp$ have the same diagonal blocks,
	it follows from \eqref{eq:evolution} that
	\begin{equation}\label{eq:N-S^sharp}
		\begin{aligned}
			-\langle N,S^\sharp\rangle
			&\le-\langle N,S^\sharp-\widehat S^\sharp\rangle\\
			&=4\langle X,B^\sharp-\widehat B^\sharp\rangle\\
			&=8d\langle X^\sharp,\overline B\rangle.
		\end{aligned}
	\end{equation}
	To see the last equality, let
	$f(t)=\det(\overline B+tX)$. Then
	\[
	f'(t)=\langle X,(\overline B+tX)^\sharp\rangle
	=\langle X,\overline B^\sharp\rangle
	+2t\langle X^\sharp,\overline B\rangle+3t^2\det X.
	\]
	Since $B=\overline B+\frac d2X$ and
	$\widehat B=\overline B-\frac d2X$, we obtain
	\[
	\langle X,B^\sharp-\widehat B^\sharp\rangle
	=f'(d/2)-f'(-d/2)
	=2d\langle X^\sharp,\overline B\rangle.
	\]
	
	Combining \eqref{eq:N-S^2} with \eqref{eq:N-S^sharp}, we obtain
	\begin{equation}\label{eq:midpoint}
		\ell(Q(S))
		\le8d\langle X^\sharp,\overline B\rangle
		-\frac{2d^2}{\sqrt3}.
	\end{equation}
	
	By homogeneity, we may assume that $R=4$. Set
	\[
	Z:=2X^\sharp,\qquad
	r:=\min\left\{|Z-\widehat B|,\frac1{\sqrt3}\right\}.
	\]
	By Lemma~\ref{lem:cofactor}, we have $|Z|^2-1\le r^2$.
	Moreover, since $|\overline B-\widehat B|=d/2$, the
	triangle inequality gives $|\overline B-Z|\ge r-d/2$.
	Thus,
	\begin{align*}
		1+|\overline B|^2-4\langle X^\sharp,\overline B\rangle
		&=1-|Z|^2+|\overline B-Z|^2\\
		&\ge|\overline B-Z|^2-r^2\\
		&\ge2r\big(|\overline B-Z|-r\big)\\
		&\ge-rd\ge-\frac d{\sqrt3}.
	\end{align*}
	Substituting this into \eqref{eq:midpoint} yields
	$\ell(Q(S))\le2d(1+|\overline B|^2)$.
	Rescaling gives \eqref{eq:reaction} and completes the proof.
\end{proof}

\medskip
\section{Proof of the main Theorem}
\label{sec:pinching}
In this section, we prove Theorem~\ref{thm:ancient} by applying the algebraic estimates established in Section~\ref{sec:midpoint}.

\begin{proof}[\bf Proof of Theorem~\ref{thm:ancient}]
	Since the flow has WPIC, we have $A_2,C_2\ge0$ throughout
	spacetime. Applying \cite[Proposition~5.1(a)]{Cao-Xie:25}
	on each connected component of the orientation cover, we obtain
	$A,C\ge0$, and hence $A^\sharp, C^\sharp \ge0$.
	
	Fix $b<0$ and restrict the flow to $(-\infty,b]$.
	We first verify
	the kernel inclusions in Lemma~\ref{lem:support}. 
	At a given spacetime point
	$(p,t)$, choose an orthonormal frame and evolve it at $p$ as in
	Section~\ref{sec:prelim}. On each nearby time slice, extend the
	frame by parallel translation along radial geodesics from $p$.
	Its first and second covariant derivatives along these geodesics
	vanish at $p$, so both its spatial covariant derivative and its
	rough Laplacian vanish there.
	
	For $u\in\ker A$ at $(p,t)$, extend $u$ with constant components
	in the induced frame. The function $\langle Au,u\rangle$ attains
	its spacetime minimum zero at $(p,t)$. Thus, by \eqref{eq:block-evolution},
	we have at $(p,t)$
	\[
	0\ge\mathcal L\langle Au,u\rangle
	=2|{}^t\!Bu|^2+4\langle A^\sharp u,u\rangle\ge0,
	\]
	where the last inequality follows from $A^\sharp\ge0$.
	Hence $\ker A\subset\ker{}^t\!B$. The same argument for $C$ gives
	$\ker C\subset\ker B$.
	
	Set $d:=d(Rm)$ and fix a spacetime point $(p,t)$ at which
	$d>0$. Let $N$ be the matrix given by Lemma~\ref{lem:support}
	at $(p,t)$ and extend it locally with constant components in
	the induced frame. Then $h:=\ell(Rm)$ is a smooth lower support
	for $d$ at $(p,t)$. By the choice of the frame and
	\eqref{eq:sol}, we have $\mathcal Lh=\ell(Q(Rm))$ at $(p,t)$.
	
	On the one hand, since $B=\widehat B+dX$ and
	$\overline B=\widehat B+\tfrac d2X$, it follows from
	$|X|=1$ and $\langle X,\widehat B\rangle\ge0$ that
	\[
	|B|^2-|\overline B|^2
	=d\langle X,\widehat B\rangle+\tfrac34d^2
	\ge\tfrac34d^2.
	\]
	Combining this with Lemma~\ref{lem:reaction} and
	\eqref{eq:R-evolution}, we obtain at $(p,t)$
	\begin{equation}\label{eq:d-evolution}
		\mathcal Lh\le\frac dR\mathcal LR-\frac{6d^3}{R}.
	\end{equation}
	
	On the other hand, by \eqref{eq:contractions}, we have
	\[
	|\widehat B|\le |A^{1/2}|\,|C^{1/2}|=R/4.
	\]
	Since $|\overline B|\le|\widehat B|+d/2$ and
	$|X^\sharp|\le1$, it follows from \eqref{eq:midpoint}
	and the Cauchy--Schwarz inequality that at $(p,t)$
	\begin{equation}\label{eq:bounds}
		\mathcal Lh=\ell(Q(Rm))
		\le 8d|\overline B|
		\le 2d(R+2d).
	\end{equation}
	
	To prove that $d\equiv0$, we adapt the perturbation argument
	used by Brendle \cite[Lemma~6.2 and Proposition~6.3]{Brendle:14}
	and Cho--Li \cite[Lemmas~4.3--4.4]{Cho-Li:23}. Suppose, for a contradiction, that $d>0$ somewhere on
	$M\times(-\infty,b]$. Set
	\[
	s:=\inf_{\{d>0\}}\frac Rd,\qquad
	\varepsilon:=\frac1{s+3},\qquad F:=R-(s+\varepsilon)d.
	\]
	Clearly, $0\le s<\infty$ and $0<\varepsilon<1$.
	By the definition of $s$, we have $F<0$ somewhere. Wherever $F<0$, we have
	$d>0$, $s\le R/d<s+\varepsilon$ and $F\ge-\varepsilon d$.
	At each such point, let $h$ be the lower support constructed
	above. Then $H:=R-(s+\varepsilon)h$ touches $F$ from above.
	At the point of contact, \eqref{eq:d-evolution} and \eqref{eq:bounds} give
	\begin{align*}
		\mathcal L H
		&=\mathcal L R-\frac Rd\,\mathcal L h
		-\left(s+\varepsilon-\frac Rd\right)\mathcal L h\\
		&\ge 6d^2-2\varepsilon d(R+2d)\\
		&\ge\big(6-2\varepsilon(s+3)\big)d^2=4d^2\ge F^2.
	\end{align*}
	
	At points where $F\ge0$, the zero function is an upper
	support for $\min\{F,0\}$. Thus the continuous function
	$\min\{F,0\}$ satisfies
	\[
	\mathcal L\min\{F,0\}\ge\min\{F,0\}^2
	\]
	in the barrier sense on $M\times(-\infty,b]$.
	After translating time, we apply Chen's maximum principle
	\cite[Corollary~2.4]{Cho-Li:23} to obtain $F\ge0$,
	contradicting the fact that $F<0$ somewhere.
	
	We conclude that $d=0$ and hence $Rm\ge0$ for $t\le b$.
	Since $b<0$ was arbitrary, continuity gives the result up to $t=0$. This finishes the proof of Theorem~\ref{thm:ancient}.
\end{proof}

\medskip

\end{document}